\documentclass[11pt]{article}
\usepackage[T1]{fontenc}
\usepackage{lmodern,amsmath,amssymb,amsthm,booktabs,array,enumitem}
\usepackage[a4paper,textwidth=6.4in,vmargin=1.05in]{geometry}
\usepackage[hidelinks]{hyperref}
\newtheorem{theorem}{Theorem}[section]
\newtheorem{lemma}[theorem]{Lemma}
\newtheorem{proposition}[theorem]{Proposition}

\makeatletter
\newenvironment{localtable}{\par\medskip\noindent\begin{minipage}{\linewidth}%
\def\@captype{table}\centering}{\end{minipage}\par\medskip}
\makeatother
\title{The first two extremal values of complementary normalized Laplacian gaps}
\author{\small\itshape Xianhao Meng$^{1}$  \qquad Zhiyuan Zhang$^{2}$}
\date{\small $^{1}$School of Mathematical Sciences and LPMC, Nankai University, Tianjin 300071, China\\
$^{2}$Center for Combinatorics and LPMC, Nankai University, Tianjin 300071, China\\[4pt]
\texttt{xianhaomeng@163.com}, \texttt{jsam0331@163.com}}
\begin{document}
\maketitle
\begin{abstract}
For the normalized Laplacian gap \(\gamma(G)\), we determine the first two distinct values of \(S(G)=\gamma(G)+\gamma(\overline G)\) and \(M(G)=\max\{\gamma(G),\gamma(\overline G)\}\) at every order, together with all attaining pairs. For \(n\ge6\) the two quantities share their first and second extremal pairs: joining a vertex to two cliques whose orders differ by at most one gives the minimum, and deleting an edge from the larger clique, or from either clique if they have equal order, gives the second minimum. This proves the conjecture of Faught, Kempton and Knudson at every order \(n\ge5\) and gives the exact minimum at every even order \(n\ge6\), where the conjectured bound is strict. For even \(n\ge4\) the balanced cone uniquely minimizes the sum among connected graphs, settling the conjecture of Liu, Sun and Das. For \(n\ge6\), every connected complementary pair has \(M(G)>\eta_n\), where \(\eta_n\) is the second smallest distinct value of \(M\).

\end{abstract}

\section{Introduction}
Let \(G\) be a finite simple graph of order \(n\ge2\), with adjacency matrix \(A_G\) and degree matrix \(D_G\). Its normalized Laplacian is \(I-D_G^{-1/2}A_GD_G^{-1/2}\) on the nonisolated vertices, with zero rows and columns at isolated vertices~\cite{Chung}. Let \(\gamma(G)\) denote its second smallest eigenvalue, the normalized Laplacian gap. In particular, \(\gamma(G)=0\) if \(G\) is disconnected.

How small can the gaps of \(G\) and its complement \(\overline G\) be simultaneously? Two natural quantities to minimize are
\[
 S(G)=\gamma(G)+\gamma(\overline G),\qquad
 M(G)=\max\{\gamma(G),\gamma(\overline G)\}.
\]
Let \(S_n\) and \(M_n\) be the minima over all graphs of order \(n\). Determining \(S_n\) and \(M_n\) is a Nordhaus--Gaddum problem~\cite{NG,NGsurvey}. Since \(S(G)=M(G)\) whenever one graph is disconnected, it is natural to ask whether the first two distinct values of \(S\) and \(M\) coincide.

Let \(K_j\) and \(I_j\) be the complete and empty graphs on \(j\) vertices, with \(\sqcup\) and \(\vee\) denoting disjoint union and join. For \(n\ge3\) let
\[
 a=\lfloor(n-1)/2\rfloor,\quad b=\lceil(n-1)/2\rceil,\quad
 B_n=K_1\vee(K_a\sqcup K_b),\quad \beta_n=\gamma(B_n).
\]
The vertex of \(K_1\) is isolated in \(\overline{B_n}\), so \(S(B_n)=M(B_n)=\beta_n\).
When \(n=2k+1\), the potential taking values \(1\) and \(-1\) on the two cliques and zero at the vertex of \(K_1\) has Rayleigh quotient \(1/k=2/(n-1)\).
The \(n\ge5\) conjecture of Faught, Kempton and Knudson~\cite{FKK} asserts that \(M(G)\ge 2/(n-1)\), with equality precisely for the pair \(B_n,\overline{B_n}\) at odd orders, up to isomorphism and interchange.

Sun, Zhang and Das~\cite[Theorem~1.1]{SZD} proved the conjecture for \(n\ge488\), with equality only at odd orders, and characterized the extremal pairs in that range. They also determined the optimal asymptotic exponent and the sharp leading constants for connected complementary pairs~\cite[Theorems~1.3 and~1.4]{SZD}. We prove the conjecture at every order \(n\ge5\) and determine the first two exact values and all attaining pairs.

Liu, Sun and Das~\cite[Theorem~1.5]{LSD} proved that \(S(G)\ge2/(n-1)\) for \(n\ge3\) and characterized equality. For odd \(n\), the test potential above and this equality case give the following theorem. The new case is even \(n\).

\begin{theorem}\label{thm:1}
For every \(n\ge3\), \(S_n=\beta_n\). Up to isomorphism and interchange, the unique minimizing pair is \(B_n,\overline{B_n}\).
\end{theorem}

We call a complementary pair connected if both members are connected. At even orders Theorem~\ref{thm:1} settles Conjecture~5.1 of Liu, Sun and Das~\cite{LSD}, which concerns the minimum of the sum over connected graphs. Indeed, for \(n=2s+2\) with \(s\ge1\), the only connected member of the minimizing pair is \(B_n=K_1\vee(K_s\sqcup K_{s+1})\).

\begin{theorem}\label{thm:2}
For \(n\ge3\) with \(n\ne4\), \(M_n=\beta_n\). Up to isomorphism and interchange, the unique minimizing pair is \(B_n,\overline{B_n}\). At order four, \(M_4=1/2\), attained only by the self-complementary path \(P_4\).
\end{theorem}

For odd \(n\ge3\), \(\beta_n=2/(n-1)\). For even \(n\ge4\), the gap lies strictly between \(2/(n-1)\) and \(2/(n-2)\). Proposition~\ref{prop:1} gives its exact value as the smaller root of
\[
 \lambda^2-\left(1+\frac{n-1}{ab}\right)\lambda
             +\frac{n}{ab}-\frac{2}{n-1}=0.
\]
Thus Theorem~\ref{thm:2} proves the Faught--Kempton--Knudson conjecture~\cite{FKK} and gives the sharp bound at every even order \(n\ge6\). At order two the only complementary pair is \(K_2,\overline{K_2}\), and \(S_2=M_2=2\).

We rank the distinct values of each objective, counting ties only once. For \(n\ge5\) let \(B_n^-\) be obtained from \(B_n\) by deleting one edge of the copy of \(K_b\) in its base \(K_a\sqcup K_b\). If \(a=b\), deleting any edge of either clique gives the same graph up to isomorphism. Let \(\eta_n=\gamma(B_n^-)\). The bull consists of a triangle with two pendant edges at distinct vertices, and the subdivided \(K_{1,3}\) is the tree obtained by subdividing one edge of \(K_{1,3}\).

\begin{theorem}\label{thm:3}
For every \(n\ge6\), the second smallest distinct value of each of \(S\) and \(M\) is \(\eta_n\), attained only by \(B_n^-\) up to isomorphism and complementation. At order five the assertion still holds for \(S\). For \(n=5\), the second smallest distinct value of \(M\) is \((7-\sqrt{13})/6\). It is attained exactly by the two pairs represented by the bull and the subdivided \(K_{1,3}\).
\end{theorem}

Together with Theorems~\ref{thm:1} and~\ref{thm:2}, this shows that for \(n\ge6\), \(S\) and \(M\) share both their first and second extremal pairs.

The value \(\eta_5\) is \((5-\sqrt5)/4\). For \(n\ge6\) we give a determinant of order four for \(\eta_n\) at the end of Section~\ref{sec:1}. Section~\ref{sec:4} gives all values and attaining pairs needed for \(n<5\).

If one graph is disconnected, the conjectured bound on \(M\) and its equality cases follow from the strict majority partition theorem~\cite[Theorem~2 and Corollary~5]{majority}. Liu, Sun and Das~\cite[Theorem~1.7]{LSD} also obtained this result. At even orders \(n\ge4\), the two smallest values for such pairs both exceed \(2/(n-1)\). The bound in~\cite[Theorem~1.7]{LSD} gives strict inequality at even orders, while Proposition~\ref{prop:2} below determines both values for \(n\ge5\).

For pairs in which both graphs are connected, Kim and Madras~\cite{KM} studied the order of the larger gap. Schubr~\cite[Theorems~1.1 and~1.2]{Schubr} determined its asymptotic minimum \(54^{1/4}n^{-3/4}(1+o(1))\) for such pairs. His explicit lower bound \((9/56)^{3/4}(n-1)^{-3/4}\) exceeds \(2/(n-2)\) for all sufficiently large \(n\). For the exact second minimum we need the strict bound \(M(G)>\eta_n\) at every order \(n\ge6\), including the small orders.

For the combinatorial Laplacian, Einollahzadeh and Karkhaneei~\cite{EK} proved that the two algebraic connectivities sum to at least one. For its equality cases, see~\cite[Conjecture~1]{Afshari}. Bueno and P\'erez~\cite{BP} determined the minimum of the larger of the two algebraic connectivities at every order \(n\ge4\). When both graphs are connected, Chen, Guo and Wang~\cite{CGW} determined the minimum of the sum at each order \(n\ge4\).

A vertex adjacent to all other vertices is \emph{universal}, and a graph with such a vertex is a \emph{cone}. Suppose one graph is disconnected. In Section~\ref{sec:1} we show that for \(n\ge5\), if \(M(G)\le\eta_n\), then the connected graph is a cone. A single inequality bounds both the difference between the sizes of the two parts determined by the signs of a gap potential and the term \(P_G(x)\) from Lemma~\ref{lem:1}. At even orders the deleted nonedge may lie in either clique. The same test potential \(b,-a,0\) has equal energy on the two resulting graphs, and comparing their degree-weighted variances determines which gives the smaller gap.

For \(n\ge6\) we then prove \(S(G)\ge M(G)>\eta_n\) whenever both graphs are connected, so no connected pair attains either of the first two distinct values. Section~\ref{sec:2} treats pairs without leaves. At orders six through nine, a small gap forces a cut with few edges in each graph. Counting pairs of vertices that cross both cuts shows that the two cuts cannot both be sparse. At larger orders, the neighborhoods of the vertices of maximum and minimum entries of a gap potential give a lower bound on the complementary gap. In Section~\ref{sec:3} we use a leaf and its neighbor to compare two means on the remaining vertices. After reducing to \(k\ge2\), we show that if the neighbor of the chosen leaf has degree at least four, the remaining complement has a component of order at least \(n-3\). Section~\ref{sec:4} combines the bounds and explains why the two rankings differ at orders four and five.

\section{Preliminaries}\label{sec:prelim}
Let \(G\) be a finite simple graph with vertex degrees \(d_i\), degree matrix \(D_G\) and Laplacian \(L_G=D_G-A_G\), where \(A_G\) is the adjacency matrix. For a real function \(f\) on \(V(G)\), define its energy \(\mathcal E_G(f)\) and degree-weighted variance \(\mathcal V_G(f)\) by
\[
 \mathcal E_G(f)=\sum_{ij\in E(G)}(f_i-f_j)^2,\qquad
 \mathcal V_G(f)=\min_{c\in\mathbb R}\sum_i d_i(f_i-c)^2.
\]
Here \(\mathcal V_G(f)\) is unnormalized. Both \(\mathcal E_G(f)\) and \(\mathcal V_G(f)\) are invariant under adding a constant to \(f\).

If \(G\) is connected and has at least two vertices, then \(\gamma(G)\) is the minimum of \(\mathcal E_G(f)/\mathcal V_G(f)\) over all nonconstant \(f\). We call any vector attaining this minimum a \emph{gap potential}. For example, if \(u\) is an eigenvector of the normalized Laplacian for \(\gamma(G)\), then \(f=D_G^{-1/2}u\) is a gap potential with \(L_G f=\gamma(G)D_G f\) and \(\sum_i d_i f_i=0\). A gap potential need not have degree-weighted mean zero.

Unless weights are specified, we take the mean over the indicated coordinates with equal weights. To compare a graph and its complement, we translate and scale their gap potentials to have mean zero and Euclidean norm one. For any gap potential \(x\), subtracting its degree-weighted mean \(\xi\) gives one with degree-weighted sum zero. Hence
\[
 L_G x=\gamma(G)D_G(x-\xi\mathbf 1),\qquad
 \xi=\frac{\sum_i d_i x_i}{\sum_i d_i}.
\]

\begin{lemma}\label{lem:1}
Let \(x\) be a mean-zero vector on a graph \(G\) of order \(k\ge2\). Partition the vertices into sign sets \(A,B\), assigning zeros arbitrarily. Let \(\mathcal F\) consist of the nonedges within the sets and the edges between them, with \(P_G(x)=\sum_{ij\in\mathcal F}|x_ix_j|\). Then
\[
 \sum_i d_i x_i^2-\mathcal E_G(x)=x^{\mathsf T}A_Gx
 =\tfrac12\|x\|_1^2-\|x\|_2^2-2P_G(x).
\]
If \(\|x\|_2=1\), let \(\theta_G(x)=k-2-2x^{\mathsf T}A_Gx=k-\|x\|_1^2+4P_G(x)\). Then
\[
 (|A|-|B|)^2\le k\big(k-\|x\|_1^2\big)\le k\theta_G(x).
\]
\end{lemma}
\begin{proof}
Expanding the energy gives the first equality. Replacing \(G\) by the two cliques on \(A,B\) increases the adjacency form by \(2P_G(x)\). Each set has absolute mass \(\|x\|_1/2\), giving the identity.

For a unit vector let \(u_i=\|x\|_1|x_i|\) and let \(\sigma_i\) be \(1\) on \(A\) and \(-1\) on \(B\). Then
\[
 \sum_i(1-u_i)^2=k-\|x\|_1^2,\qquad \sum_i \sigma_i u_i=0.
\]
Apply Cauchy's inequality to \(\sum_i\sigma_i(1-u_i)=|A|-|B|\).
\end{proof}

Let \(\mu_2(G)\) denote the second smallest eigenvalue of \(L_G\), the algebraic connectivity of \(G\).
We first give a short argument separating the sum for connected pairs from the second cone value.
For a mean-zero unit vector \(x\), the estimate of Schubr~\cite[p.~6, Step~4]{Schubr} follows by extending the following edge sum to all pairs. For an arbitrary mean-zero \(x\), the sum of \((x_i+x_j)^2\) over all \(i<j\) equals \((n-2)\|x\|^2\).
\[
 2\mathcal V_G(x)\le\mathcal E_G(x)+\sum_{ij\in E(G)}(x_i+x_j)^2
 \le \mathcal E_G(x)+n-2 .
\]
Thus \(\gamma(G)\ge2\mu_2(G)/(n-2+\mu_2(G))\) for connected \(G\) of order \(n\ge3\). Liu, Sun and Das~\cite[Lemma~2.5]{LSD} also proved this inequality.
If both graphs are connected and \(n\ge6\), Chen, Guo and Wang~\cite[Theorem~1.1]{CGW}
give \(\mu=\mu_2(G)+\mu_2(\overline G)>1.38\). Bounding both denominators by \(n-2+\mu\) yields
\[
 S(G)\ge\frac{2\mu}{n-2+\mu}>\frac2{n-2}>\eta_n ,
\]
where the middle inequality follows from \((n-2)/(n-3)\le4/3<1.38<\mu\) and the last comparison from the test potentials at the start of Section~\ref{sec:2}. This argument treats \(S\) alone; the stronger separation for \(M\) is proved independently of~\cite{CGW} in Sections~\ref{sec:2} and~\ref{sec:3}.
We prove \(M(G)>\eta_n\) directly for connected pairs with \(n\ge6\).

We use the following identity of Einollahzadeh and Karkhaneei~\cite[proof of Lemma~4]{EK} to compare the energies on complementary graphs. Here \(\langle x,y\rangle=\sum_i x_i y_i\) denotes the Euclidean inner product.

\begin{lemma}\label{lem:2}
If \(x,y\in\mathbb R^n\) have mean zero and unit Euclidean norm, then
\begin{equation}\label{eq:1}
 \sum_{i<j}(x_i-x_j)^2(y_i-y_j)^2
   =1+n\sum_i x_i^2y_i^2+2\langle x,y\rangle^2 .
\end{equation}
\end{lemma}
\begin{proof}
In the ordered-pair expansion, the two cubic-linear sums are zero since \(x\) and \(y\) have mean zero; dividing by two gives
\[
 \begin{aligned}
 &\sum_{i<j}(x_i-x_j)^2(y_i-y_j)^2\\
 &\quad=n\sum_i x_i^2y_i^2+\|x\|_2^2\|y\|_2^2+2\langle x,y\rangle^2\\
 &\qquad-2\left(\sum_i x_i^2y_i\right)\left(\sum_j y_j\right)
 -2\left(\sum_i x_i y_i^2\right)\left(\sum_j x_j\right).
 \end{aligned}
\]
The product of their squared norms is one.
\end{proof}

Let \(R(x)=\max_i x_i-\min_i x_i\). For \(ij\in E(G)\) we use \((y_i-y_j)^2\le R^2(y)\), and for \(ij\in E(\overline G)\) we use \((x_i-x_j)^2\le R^2(x)\). Splitting the sum in~\eqref{eq:1} gives
\[
 \sum_{i<j}(x_i-x_j)^2(y_i-y_j)^2
 \le R^2(y)\mathcal E_G(x)+R^2(x)\mathcal E_{\overline G}(y).
\]

We shall apply the next estimate only for \(n\ge10\).

\begin{lemma}\label{lem:3}
Let \(G,\overline G\) be connected graphs of order \(n\ge7\) with
\(M(G)\le s\le1/3\). Take gap potentials \(x,y\) of mean zero and
unit norm on \(G,\overline G\), respectively. If
\(Q=\max\{R^2(x),R^2(y)\}\) and \(\ell=\sum_i|x_i y_i|\), then
\[
 \frac{2(1-s)}{sQ}(1+\ell^2)
 \le n-4+n\ell-(2-4/n)\ell^2 .
\]
\end{lemma}
\begin{proof}
Let \(P_x=P_G(x)\) and \(P_y=P_{\overline G}(y)\) be the sums of absolute products over the pairs in Lemma~\ref{lem:1}. By that lemma, with \(K=s/[2(1-s)]\),
\[
 \mathcal E_G(x)\le s\sum_i d_i x_i^2
 =s\big(\mathcal E_G(x)+x^{\mathsf T}A_Gx\big),\qquad
 \mathcal E_G(x)\le K(\|x\|_1^2-2-4P_x).
\]
Let \(z_i=|x_i y_i|\), \(w=\sum_i z_i^2\) and \(b=\langle x,y\rangle\).
The signs agree in \(x\) exactly when they agree in \(y\). As the two graphs are complementary, exactly one penalty counts the pair.
If \(x_i y_i,x_j y_j\) have the same nonzero sign, then \(ij\) contributes
at least \(\min\{|x_ix_j|,|y_i y_j|\}\ge2z_i z_j\) to \(P_x+P_y\),
since both products have absolute value at most \(1/2\). The two sign
sets have total weights \((\ell\pm b)/2\). Hence
\(2(P_x+P_y)\ge \ell^2+b^2-2w\).

The matrix with columns \(|x|,|y|\) has largest squared singular value
\(1+\ell\), so \(\|x\|_1^2+\|y\|_1^2\le n(1+\ell)\) by applying its transpose
to \(\mathbf1\). Combining the two energy bounds with~\eqref{eq:1}
and the edge partition following Lemma~\ref{lem:2} gives
\[
 1+nw+2b^2\le QK(n-4+n\ell-2\ell^2-2b^2+4w).
\]
Since \(Q\le2\) and \(K\le1/4\), we have \(n>4QK\). Move \(4QKw\) to the left; the coefficient of \(w\) is \(n-4QK>0\), so we may use \(w\ge\ell^2/n\) and omit the nonnegative multiple of \(b^2\).
\end{proof}

\section{Pairs with a disconnected graph}\label{sec:1}
We first compute \(\beta_n=\gamma(B_n)\).

\begin{proposition}\label{prop:1}
Let \(a,b\ge1\), \(m=a+b\), and let \(G=K_1\vee(K_a\sqcup K_b)\). Then \(\gamma(G)\) is the smaller root of
\[
 mab\lambda^2-(m^2+mab)\lambda+m(m+1)-2ab=0.
\]
For the balanced choice defining \(B_n\), odd \(n\) gives \(\beta_n=2/(n-1)\). For even \(n\ge4\), with \(m=n-1\), we have
\[
 \frac{2}{m}<\beta_n<\frac{2}{m}+\frac{4}{m(m^2-1)}<\frac{2}{m-1}.
\]
\end{proposition}
\begin{proof}
Let \(f\) take the values \(x\) and \(y\) on the two cliques, respectively, and the value \(c\) at the universal vertex. The vertices in the two cliques have degrees \(a\) and \(b\), respectively, and their common neighbor has degree \(m\). The subspace of vectors constant on each part is invariant under \(D_G^{-1}A_G\). Within each part the vertex equations coincide, so summing \(L_Gf=\lambda D_Gf\) over each of the three parts gives
\[
 a(x-c)=\lambda a^2x,\quad
 a(c-x)+b(c-y)=\lambda mc,\quad
 b(y-c)=\lambda b^2y .
\]
The determinant gives the zero eigenvalue and the quadratic in \(\lambda\). Vectors supported on one clique and summing to zero there give the remaining eigenvalues \(1+1/a\) and \(1+1/b\), with multiplicities \(a-1\) and \(b-1\) in these two subspaces. The quadratic is positive at zero and has value \(m-2ab\le0\) at \(\lambda=1\), since \(a,b\ge1\), so its smaller root is the gap.

For odd \(n\) we have \(a=b\). The antisymmetric potential \(x=-y\ne0,\ c=0\) gives the root \(1/a\). The two roots sum to \(1+2/a\), so the other is \(1+1/a\). Thus \(\beta_n=1/a=2/(n-1)\) for odd~\(n\).

For even \(n\) let \(P\) be the quadratic on the left in the statement, with leading coefficient \(mab\). Since \(4ab=m^2-1\),
\[
 P(2/m)=1-1/m,\qquad P\big(2/m+1/(mab)\big)=-1/m .
\]
Its smaller root lies strictly between the two test points. The last inequality follows from \(m\ge3\).
\end{proof}

For cones, Liu, Sun and Das~\cite[Lemma~3.3]{LSD} proved the lower bound \(2/(n-1)\) and characterized equality. The next lemma gives the exact minimum at every order \(n\ge3\).
\begin{lemma}\label{lem:4}
For every cone \(G\) of order \(n\ge3\), \(\gamma(G)\ge\beta_n\), with equality only for \(G\cong B_n\).
\end{lemma}
\begin{proof}
Let \(G=K_1\vee H\), with universal vertex \(z\) and \(m=n-1\). It suffices to consider \(t=\gamma(G)\le\beta_n\le1\). A gap potential cannot be constant on \(H\). Otherwise, after translation it would be supported on \(z\), with variance strictly smaller than its energy. Translate and scale it so that its restriction \(x\) to \(H\) has mean zero and norm one. Let \(c\) be its value at \(z\) and let
\[
 Q=mc^2+\mathcal E_H(x),\qquad D=m-2/t .
\]
Its energy is \(1+Q\). Evaluating the variance at shift zero gives \(V\le mc^2+1+\sum_i d_H(i)x_i^2=1+Q+x^{\mathsf T}A_Hx\), since the terms \(2cx_i\) sum to zero. Dividing the energy by \(t\) therefore gives
\[
 D\ge \theta_H(x)+2(t^{-1}-1)Q,\qquad \theta_H(x)=m-2-2x^{\mathsf T}A_Hx .
\]
As in Lemma~\ref{lem:1}, let \(\mathcal F\) consist of nonedges within the sign sets \(A,B\) of \(x\) and edges between them. Let \(d=\big||A|-|B|\big|\), \(u_i=\|x\|_1|x_i|\) and \(P=m(m-\|x\|_1^2)=m\sum_i(1-u_i)^2\). Since \(\|x\|_1^2\le m\), we have
\begin{equation}\label{eq:2}
 mD\ge P+4\sum_{ij\in\mathcal F}u_i u_j+m(m-2-D)Q,\qquad P\ge d^2 .
\end{equation}
Here \(m-2-D\ge0\), since \(t\le1\).
For any \(ij\in\mathcal F\),
\[
 P+4u_i u_j\ge2\big((1-u_i)^2+(1-u_j)^2+2u_i u_j\big)\ge2 .
\]
If \(t\le\beta_n\), Proposition~\ref{prop:1} gives \(mD\le2m^2/(m^2+1)<2\). Thus \(\mathcal F\) is empty and \(d^2<2\). Hence \(H\) is the disjoint union of two cliques whose orders differ by at most one, which gives \(G\cong B_n\).
\end{proof}

We next give an inequality for joins that we will also use when both graphs are connected. Suppose a graph \(F\) contains every edge between the parts \(U,V\) of a partition, of sizes \(a,b\) respectively. For a mean-zero vector \(x\), let \(X=\sum_U x_i\). If \(0\le s\le1\) and \(r=1-s\), then
\begin{equation}\label{eq:3}
\begin{aligned}
 r\mathcal E_F(x)-s x^{\mathsf T}A_F x
 &\ge [rb-s(a/2-1)]\|x_U\|^2\\
 &\quad+[ra-s(b/2-1)]\|x_V\|^2+(1+r)X^2 .
\end{aligned}
\end{equation}
Indeed, the cross edges contribute \(b\|x_U\|^2+a\|x_V\|^2+2X^2\) to the energy and \(-2X^2\) to the adjacency form. Let \(p_U,q_U\) be the total positive and absolute negative masses on \(U\), so \(p_U+q_U=\|x_U\|_1\) and \(p_U-q_U=X\). In \(U\) the sum of the squares of the sums over the two sign sets is \((\|x_U\|_1^2+X^2)/2\). Keeping only products of the same sign bounds the adjacency form on \(U\) by \((a/2-1)\|x_U\|^2+X^2/2\), and likewise on \(V\).

\begin{lemma}\label{lem:5}
If \(\overline G\) is disconnected and has no isolated vertex, then \(\gamma(G)\ge4/n\).
\end{lemma}
\begin{proof}
Let \(U\) be the vertex set of a component of \(\overline G\) and \(V=V(G)\setminus U\). Both sizes \(a=|U|\) and \(b=|V|\) are at least two, and \(G\) contains all edges between \(U\) and \(V\). Let \(s=4/n\) and \(r=1-s\). In~\eqref{eq:3} the two coefficients of the squared norms are
\[
 rb-s(a/2-1)=\frac{(n-2)(b-2)}n,\qquad
 ra-s(b/2-1)=\frac{(n-2)(a-2)}n .
\]
Both are nonnegative. For every mean-zero \(x\) we therefore have
\[
 \mathcal E_G(x)-s\sum_i d_i x_i^2
 =r\mathcal E_G(x)-s x^{\mathsf T}A_Gx\ge0 .
\]
Since \(\mathcal V_G(x)\le\sum_i d_i x_i^2\) and we can translate any potential to have mean zero, the variational characterization gives the claim.
\end{proof}

Thus, if \(\overline G\) is disconnected and \(\gamma(G)<4/n\), then \(G\) has a universal vertex.

We now combine the cone bound with the joining bound to determine the first two values when one graph is disconnected.

\begin{proposition}\label{prop:2}
For \(n\ge5\), among pairs with a disconnected member the first two distinct values of both \(S\) and \(M\) are \(\beta_n,\eta_n\). The unique attaining pairs are represented by \(B_n,B_n^-\), respectively.
\end{proposition}
\begin{proof}
Suppose \(\overline G\) is disconnected and let \(t=\gamma(G)\le\eta_n\). We classify every competitor with \(t\le\eta_n\), first bounding \(\eta_n\) from above using a test potential on the candidate itself. Let \(m=n-1\ge5\).
Let \(a\le b\) be the two clique orders in \(B_n\), so \(b-a=\epsilon\). Let \(W=m+a^2+b^2-2\), the total degree of \(B_n^-\). On \(B_n^-\) we take the values \(b,-a,0\) on the first clique, the second clique with one edge deleted, and the universal vertex, respectively. The energy and variance are
\[
 mab,\qquad 2a^2(b^2-1)-\frac{a^2(2-b\epsilon)^2}{W}.
\]
The degree-weighted sum is \(a(2-b\epsilon)\), so centering subtracts \(a^2(2-b\epsilon)^2/W\).
Since \(t\le\eta_n\) and \(m-2/t\) is increasing in \(t\), with \(D=m-2/t\) the trial quotient gives
\begin{equation}\label{eq:4}
 mD\le
 \begin{cases}
 4+8/W &(\epsilon=0),\\
 6m/(m+3)&(\epsilon=1).
 \end{cases}
\end{equation}
In either case
\[
 mD<2+\frac{4m}{m+4}<\min\left\{m,\frac{6m^2}{m^2+6}\right\}.
\]
For even \(m\), we use \(m\ge6\) and \(W\ge22\). Thus \(D<1\). If \(\overline G\) has no isolated vertex, Lemma~\ref{lem:5} gives \(t\ge4/n\), hence \(D\ge(m-1)/2>1\). Consequently \(G\) is a cone. By Lemma~\ref{lem:4} and the bounds on \(mD\) above,
\[
 2/m\le t<2/m+12/m^3<1/2 .
\]
The bound \(mD<6m^2/(m^2+6)\) is equivalent to \(t<2/m+12/m^3\).

Here \(m=n-1\), \(Q=mc^2+\mathcal E_H(x)\) and \(D=m-2/t\); for an edge \(ij\) between the sign sets, \(m(x_i-x_j)^2\ge(u_i+u_j)^2\).
In~\eqref{eq:2}, \(x\) is the mean-zero unit restriction of the potential to the base of the cone and \(u_i=\|x\|_1|x_i|\). For an edge \(ij\) between the sign sets, let \(v=u_i+u_j\). Its contribution to \(mQ\) is at least \(v^2\), so
\[
 mD\ge \tfrac m2(2-v)^2+(m-1-D)v^2+(m/2-1)(u_i-u_j)^2\ge m,
\]
using \(4u_i u_j=v^2-(u_i-u_j)^2\) and \(m-1-D\ge m/2\). This is impossible. For a nonedge \(ij\) within a sign set,
\[
 \tfrac12P+4u_i u_j
 \ge \tfrac m2\big((1-u_i)^2+(1-u_j)^2\big)+4u_i u_j
 \ge \frac{4m}{m+4}.
\]
Apply the bound above to each nonedge with half of \(P\); the two charges use \(P\) only once, even when the nonedges meet.
The quadratic is minimized at \(u_i=u_j=m/(m+4)\). Two nonedges, even if incident, would give \(mD\ge8m/(m+4)>2+4m/(m+4)\). Also \(d^2\le mD<6\). If \(d=2\), even one nonedge gives \(mD\ge2+4m/(m+4)\).

To exclude \(d=2\) with no deleted edge, let \(P_2\) be the quadratic in Proposition~\ref{prop:1} for the two orders \((m\pm2)/2\). Then
\[
 P_2(2/m)=4-4/m,\qquad -P_2'(2/m)=m^3/4-m+4\le m^3/4 .
\]
By Proposition~\ref{prop:1}, \(P_2(t)=0\), while the tangent at \(2/m\) and \(2/m\le t<2/m+12/m^3\) give \(P_2(t)>4-4/m-3=1-4/m>0\), a contradiction.

Thus \(d=\epsilon\). With no deletion we have the minimum. Apart from \(B_n\) and \(B_n^-\), the only remaining possibility with \(t\le\eta_n\) is \(b=a+1\) with one edge missing from the smaller clique. Take a gap potential of degree-weighted mean zero. It is constant, say \(y\), on the intact clique, and the two ends of the nonedge have the same value \(u\), by subtracting the respective eigenvalue equations and using \(t<1\). If \(c\) is the value at the universal vertex, the equations on the intact clique, at the universal vertex and at the two ends give
\[
 c=(1-bt)y,\qquad [b-(a-1)t]u=-by+[1+m(1-t)]c .
\]
Any remaining vertices of the smaller clique have a common value, obtained by subtracting their eigenvalue equations, and their sum is zero by the equation at the universal vertex.
If \(y=0\) then \(c=u=0\) and the other entries are equal and sum to zero, contradicting nonconstancy. Scale to \(y=-1\), so \(c=bt-1\ge1/m\). Then
\[
 [b-(a-1)t](u-1)=(a-1)t+[1+m(1-t)]c\ge2-2/m-t>1 .
\]
Hence \(u>1+1/b\), giving
\[
 \frac{u-1}{u+1}>\frac1{2b+1}>\frac1{b^2-1}=\frac2W
\]
since \(b\ge3\).
Keeping the old potential fixed, we restore the nonedge and delete an edge of the intact clique. Both edges have zero energy, so recentering with the new degrees gives weighted sum \(2(u+1)\) and increases the degree-weighted variance by
\(2(u^2-1)-4(u+1)^2/W>0\).
Hence \(\gamma(B_n^-)<t\), a contradiction.

For \(n=5\), \(B_5^-=K_1\vee(K_2\sqcup I_2)\). The two parts \(I_2,K_2\) and the universal vertex give equations \((1-\lambda)x=(1-2\lambda)y=c\), \(x+y=2(1-\lambda)c\). The nonzero roots satisfy \(4\lambda^2-10\lambda+5=0\), and within-part differences give \(1,3/2\). Thus \(\eta_5=(5-\sqrt5)/4<4/5\). By Lemma~\ref{lem:5}, \(G=K_1\vee H\). The variance estimate in Lemma~\ref{lem:4} implies
\begin{equation}\label{eq:5}
 \sqrt5\,x^{\mathsf T}A_H x\ge1+\mathcal E_H(x)
\end{equation}
for the mean-zero unit restriction \(x\), since \(\eta_5^{-1}-1=1/\sqrt5\).

If \(H\) is connected, a spanning tree gives \(\mathcal E_H(x)\ge2-\sqrt2>1/2\), using the path or star on four vertices. For sign sets of sizes \(1,3\), the singleton entry has square at most \(3/4\), so the adjacency form is at most \(1/2\) by Lemma~\ref{lem:1}. For sizes \(2,2\), fill in both edges within the two sets and keep just one edge across. For this fixed \(x\), the operation cannot decrease \(x^{\mathsf T}A_Hx\); the resulting graph is \(P_4\). Its maximum adjacency quotient on the mean-zero subspace is \((\sqrt5-1)/2\). Under reversal the symmetric direction has quotient \(-1/2\) and the antisymmetric block has rows \((0,1),(1,-1)\). Both cases contradict~\eqref{eq:5}.

If \(H=K_3\sqcup K_1\), Proposition~\ref{prop:1} gives \(t>5/7>\eta_5\). If \(H=P_3\sqcup K_1\), let the entries at the two leaves of \(P_3\) be \(y\pm w\) and the middle entry be \(z\). Then \(2\|x\|^2-5x^{\mathsf T}A_Hx=4(3y^2-3yz+z^2+w^2)>0\), again impossible. The remaining graphs \(H=2K_2,K_2\sqcup I_2,I_4\) give \(B_5,B_5^-\) and the star of gap one. Lemma~\ref{lem:4} gives strict separation of the first two values throughout.
\end{proof}

For \(n\ge6\), let \(m=n-1\). The gap \(\eta_n=\gamma(B_n^-)\) is the least positive root of
\[
 \det\begin{pmatrix}
 1-a\lambda&0&0&-1\\
 0&(b-1)(1-\lambda)&-(b-2)&-1\\
 0&-2&3-b\lambda&-1\\
 -a&-2&-(b-2)&m(1-\lambda)
 \end{pmatrix}=0 .
\]
Here \(a=\lfloor m/2\rfloor,\ b=\lceil m/2\rceil\). The rows correspond to the clique with no deleted edge, the two ends of the deleted edge, the other \(b-2\) vertices of their clique and the universal vertex. Vectors supported on one of the first three sets and summing to zero there give the remaining eigenvalues \(1+1/a,1,1+1/b\) with multiplicities \(a-1,1,b-3\), respectively. The gap is less than one by~\eqref{eq:4} applied to \(B_n^-\).

\section{Connected complementary graphs without leaves}\label{sec:2}

In this section and Section~\ref{sec:3} we now use \(m=n-2\). For connected complementary pairs we will use the thresholds
\[
 (s_6,\ldots,s_{12})=\left(\frac{15}{32},\frac{19}{50},\frac5{16},\frac{267}{1000},
 \frac4{17},\frac{21}{100},\frac7{37}\right),\qquad
 s_n=\frac2m-\frac7{6m^2}\quad(n\ge13).
\]
We record why \(\eta_n=\gamma(B_n^-)\le s_n\). The earlier test does not reach our thresholds at orders six and nine, so we use the following two trial potentials. At order six take values \(10,-6,-7,1\) on the clique with no deleted edge, the ends of the deleted edge, the other vertex of that clique and the universal vertex of \(B_6^-\). The degree-weighted sum is zero and the quotient is \(326/696<15/32\). For \(n=9\) the same four sets with values \(11,-10,-11,0\)
give energy \(930\) and degree-weighted variance \(3504-28^2/38\).
Thus \(\eta_9\le8835/33092<267/1000\).

Apply~\eqref{eq:4} to \(B_n^-\) with \(t=\eta_n\), replacing its \(m\) by \(m+1\). At orders \(7,8,10,11,12\) the resulting upper bounds are \(11/29,5/16,4/17,29/139,7/37\), respectively.
For \(m\ge11\) we have
\[
 m+1-2/s_n=(5m-7)/(12m-7)\ge48/125 .
\]
The upper bound for \(m+1-2/\eta_n\) in~\eqref{eq:4}, with \(m+1\) in place of \(m\) there, is \(14/41\) at \(m=11\) and at most \(6/16\) for \(m\ge12\).
The checks in~\cite[Section~7]{majority} concern the lower threshold \(2/(n-1)\).

Let \(s=s_n\) and suppose that both graphs are connected with \(M(G)\le s\). Let
\[
 r=1-s,\qquad \alpha=1/r-r,\qquad Z_X=L_X-sD_X=rD_X-A_X .
\]
For either member \(X\) the matrix \(Z_X\) is congruent to its normalized
Laplacian minus \(sI\). It therefore has at least two nonpositive
eigenvalues, counted with multiplicity. By Sylvester\'s law of inertia, eliminating a positive definite
block preserves the number of nonpositive eigenvalues, so the Schur complement still has a
two-dimensional subspace on which its quadratic form is nonpositive.
Every hyperplane meets this subspace nontrivially, so we can choose a nonzero vector of mean zero in
it. Positivity on any hyperplane through the origin would
give a contradiction.

\begin{proposition}\label{prop:3}
Let \(G,\overline G\) be connected graphs of order \(n\ge6\), both of minimum degree at least two. Then \(M(G)>s_n\).
\end{proposition}

\begin{proof}
Assume for contradiction that \(M(G)\le s=s_n\). All degrees in either graph lie
between \(2\) and \(n-3\). For \(6\le n\le9\) we will find a cut
with few edges in each graph and show that the two cuts are
incompatible. For \(n\ge10\) we use the neighborhoods of the vertices of
maximum and minimum entries of a gap potential in one graph to bound the
gap of the other.

\paragraph{Cuts at orders six through nine.}
Consider either graph, with gap \(\gamma\), and let \(\rho=1-\gamma\).
Choose a gap potential \(f\) of degree-weighted mean zero.
Since \(\rho d_i f_i=\sum_{j\sim i}f_j\) and \(\rho>1/2\),
each strict sign is present because the weighted sum is zero, and each occurs at least three times: if one occurred at most twice, the extremal equation would give \(2\rho\le1\).

Partition the vertices by sign, assigning zeros arbitrarily.
Let \(x_i=|f_i|\) and let \(l_i\) count the cut edges at \(i\).
On either side \(P\) of size \(p\), let
\[
 R=\{i\in P:l_i=0\},\quad U=\sum_{P\setminus R}x_i,\quad
 Y=\sum_P l_i x_i,\quad D_P=\sum_P d_i x_i,\quad D_R=\sum_R d_i x_i .
\]
Let \(P'\) denote the opposite side. Summing the eigenvalue equations on \(P\) gives \(\gamma D_P=Y_P+Y_{P'}\), with \(D_P=D_{P'}>0\). The two ratios \(Y/D_P\) therefore sum to \(\gamma\) (see also~\cite[Section~6, (17)]{majority}). Since \(d_i\le p-1+l_i\), we have
\begin{equation}\label{eq:6}
 Y\ge U,\qquad D_P\le(p-1)U+Y+D_R,\qquad
 D_R\le
 \begin{cases}
 0&(|R|=0),\\
 U/\rho&(|R|=1),\\
 2U/(\rho-1/2)&(|R|=2).
 \end{cases}
\end{equation}
For the last bounds, sum the vertex equations over \(R\).
The neighbors outside \(R\) contribute at most \(|R|U\).
If \(|R|=2\), the internal contribution is at most \(D_R/2\),
since the degrees are at least two. If \(D_R\le cU\) and \(Y\ge hU\) with \(h>0\), then \(U>0\), as otherwise \(Y=D_P=0\), and \(Y/D_P\ge h/(p-1+c+h)\).

\paragraph{Orders six and seven.}
Suppose the cut has at least three edges. On a side of size
three at least two vertices meet the cut. Otherwise both remaining
vertices are adjacent to the only vertex meeting it, giving that
vertex degree at least five.

At order six, if all three vertices on one side meet the cut,
then \eqref{eq:6} gives
\(\gamma\ge1/3+1/(3+1/\rho)>15/32\).
Otherwise on each side the two vertices meeting the cut have a
common neighbor on their side. The two vertices incident with cut edges
are nonadjacent, since one has at least two cut edges and the maximum degree is three.
Hence \(D_P\le U+Y+U/\rho\) on each side and
\(\gamma\ge2/(2+1/\rho)>15/32\). Thus the cut has at most two edges.

At order seven, \(\rho\ge31/50\). At most two vertices on the
side of size four meet the cut, since otherwise
\[
 \gamma\ge\frac1{3+1/\rho}+\frac1{4+1/\rho}>\frac{19}{50}.
\]
If there are at least four cut edges, exactly two vertices on
that side meet the cut, as each has at most three cut edges. On the side of size three the ratio is
at least \(1/3\) if all three vertices meet the cut. Otherwise
the cut edges form a \(K_{2,2}\): all four possible crossing edges are present, so \(Y=2U\) on this side and
\(Y/D_P\ge2/(4+1/\rho)>1/3\). In either case \eqref{eq:6} gives
\[
 \gamma\ge\frac13+\frac1{4+2/(\rho-1/2)}
 \ge\frac{71}{186}>\frac{19}{50}.
\]
Thus the cut has at most three edges, and if there are three,
they meet at most two vertices on the side of size four.

\paragraph{Orders eight and nine.}
For a smaller side of size \(p\in\{3,4\}\), we seek at most three cut edges if \(n=8\) and at most \(p\) if \(n=9\).
If such a cut exists we may use it regardless of the signs of \(f\).
Suppose there is no such cut.

If one strict sign occurs three times, take those vertices as one
side. Each has a neighbor on that side by its vertex equation.
If they induce a path, let \(d_0,d_1,d_2\) be the degrees in the
full graph of its center and ends, respectively. The equations give
\(\rho d_0x_0\le x_1+x_2\) and \(\rho d_i x_i\le x_0\) for \(i=1,2\).
Thus \(\rho^2 d_0\le1/d_1+1/d_2\le1\), forcing \(d_0=2\).
At least four cut edges give \(d_1+d_2\ge6\), so the right side
is at most \(3/4<2\rho^2\). If the three vertices induce a triangle,
their degree sum is at least ten. Normalizing the sum of their
absolute values to one gives \(\rho d_i x_i\le1-x_i\), hence
\(x_i\le1/(1+\rho d_i)\).
Each degree lies in \([2,n-3]\), and with sum \(10\), moving a unit from a smaller interior degree to a larger one cannot decrease the sum of the three bounds.
By convexity and monotonicity the sum of these three bounds is
largest for degrees \(2,3,5\) at order eight and \(2,2,6\) at order
nine. The sum is less than one even at the respective lower bounds
\(11/16,733/1000\) for \(\rho\), a contradiction.

The sign sets therefore give sides of sizes \(4,4\) or \(4,5\),
with at least four or five cut edges, respectively. On each side
at least two vertices meet the cut, and if exactly two do, each
has at least two cut edges. Indeed, otherwise a vertex accounts
for all but at most one cut edge. It has at least three cut edges
at order eight and at least four at order nine, leaving at most
two neighbors on its own side. Moving it to the opposite side leaves at most one old crossing edge and creates at most two new ones, yielding a set of three or four vertices with at most three cut edges.

We sharpen \eqref{eq:6} for a side on which two vertices
miss the cut. Let \(x,y\) be the absolute values at these vertices,
which form \(R\). If these vertices are nonadjacent, then
\(D_R\le2U/\rho\). If they are adjacent, both of degree two, and
their other neighbors are distinct, then \((\rho-1/2)D_R\le U\).
If one vertex has degree at least three, call its value \(y\). Then
\(2\rho x\le y+U\) and \(3\rho y\le x+U\), giving
\[
 D_R\le\frac{x+y+2U}{\rho}\le\frac{12\rho+5}{6\rho^2-1}U .
\]
Thus \(D_R\le7.5U\) at order eight and \(D_R\le6.21U\) at order
nine, except possibly when two adjacent vertices of degree two
have a common neighbor \(v\). The cut separating this triangle from the rest of the graph has size \(d_v-2\). It must be at least four, so \(n=9\) and \(d_v=6\). In this case
\(D_R=2x_v/(\rho-1/2)\le8.59x_v\).

On a side of size four with \(|R|\le1\) the ratio is at least
\(1/(4+1/\rho)\). For \(|R|=2\) use \(Y\ge2U\) in
\eqref{eq:6}. We obtain in both cases
\[
 \frac{Y}{D_P}\ge
 \begin{cases}
 2/(5+7.5)>5/32 &(n=8),\\
 2/(5+6.21)&(n=9).
 \end{cases}
\]
In the exceptional triangle case \(l_v\ge3\), so
\(Y\ge2U+x_v\) and \(D_P\le3U+Y+8.59x_v\). With \(u=x_v/U\in[0,1]\), the ratio is at least \((2+u)/(5+9.59u)\ge3/14.59>2/11.21\). This proves the existence of the desired cut
at order eight, as otherwise \(\gamma>5/16\).

\paragraph{The side of size five at order nine.}
If \(|R|\le2\), the ratio on this side is at least \(1/(5+6.21)\).
In the exceptional triangle case use \(l_v\ge2\) and \(Y\ge U+x_v\); the ratio there is at least \((1+u)/(5+9.59u)\).
Together the two sides give \(\gamma\ge3/11.21>0.267\).

It remains to consider \(|R|=3\) on the side of size five.
Recall that \(D_R\) is the degree-weighted mass on \(R\) and \(U\)
the unweighted mass on the rest of this side. Since every triple
has at least four cut edges, at least four edges join \(R\) to
the two vertices on this side that meet the cut. If each \(i\in R\) has at most \(2d_i/3\)
neighbors in \(R\), summing the vertex equations gives \(\rho D_R\le(2/3)D_R+3U\). Since \(\rho\ge733/1000\), this gives \(D_R\le46U\).
Otherwise a vertex of degree two has both neighbors in \(R\).
Let its absolute value be \(z\) and the sum of the other two be
\(y\). Both other vertices must be adjacent to both vertices
outside \(R\) on this side. Hence
\[
 2\rho z=y,\qquad (4\rho-1)y\le2z+2U .
\]
If the other two are nonadjacent, the second inequality uses
\(4\rho-1\le3\rho\). Thus
\(D_R\le2z+4y\le(2+8\rho)U/(4\rho^2-\rho-1)<20U\).
In either case \(Y\ge2U\) gives \(Y/D_P\ge2/52\).

On the side of size four at least three vertices meet the cut,
since at least five cut edges end at just two vertices on
the other side. If all four meet it, then \(Y/D_P\ge1/4\).
If exactly three meet it, at least two have cut degree two.
Normalize the absolute values on this side to sum to one.
Let \(x_0,d_0\) refer to the vertex missing the cut and
\(x_1,d_1\) to the vertex of cut degree one, omitting the latter
term if there is no such vertex. For fixed \(\rho\), \((3+d)/(1+\rho d)\) decreases in \(d\), whereas \((d-1)/(1+\rho d)\) increases; this gives the stated bounds at \(2\) and \(4\).
Since \(x_i\le1/(1+\rho d_i)\),
\(d_0\ge2\) and \(d_1\le4\), we have
\[
 4Y-D_P\ge3-(3+d_0)x_0-(d_1-1)x_1
 \ge3-\frac5{1+2\rho}-\frac3{1+4\rho}>0 .
\]
Here a vertex of cut degree two contributes at least three times
its absolute value. Thus \(\gamma\ge1/4+2/52>0.267\), completing
the proof that the desired cut exists.

\paragraph{Comparing the cuts.}
Choose the cuts just obtained in \(G,\overline G\), and let
their smaller sides have sizes \(p_1,q_1\) and intersection size \(i\).
Each pair crossing both partitions contributes one edge to the
two cuts together. Completing the square in \(i\), the number of
such pairs is
\[
 i(n-p_1-q_1+i)+(p_1-i)(q_1-i)
 \ge p_1q_1-\frac{(2p_1+2q_1-n)^2}{8}.
\]
Since \(2p_1+2q_1\ge12\), the lower bound increases strictly from \(n=8\) to \(n=9\).
For \(n=8,9\) the right side is at least its value at eight,
\[
 p_1+q_1+1-\tfrac12\big((p_1-3)^2+(q_1-3)^2\big)\ge p_1+q_1 ,
\]
since \(p_1,q_1\in\{3,4\}\). At order eight the bound exceeds six,
and at order nine it strictly exceeds \(p_1+q_1\). Both contradict
the bounds of six and \(p_1+q_1\), respectively, on the total cut size.
At orders six and seven, \(p_1=q_1=3\) gives at least five and six
pairs, respectively, against at most four and six cut edges.
Only order seven remains, with \(i=1\) by \(2i^2-5i+9\le6\) and exactly three edges
in each cut, all crossing both partitions. Let the two triples be
\(\{v\}\cup B\) and \(\{v\}\cup C\), respectively, and let \(L\)
consist of the other two vertices. The six pairs are the two from
\(v\) to \(L\) and the four between \(B\) and \(C\).
If one graph has both edges from \(v\) to \(L\), its third cut edge
meets a third vertex on the side of size four. Otherwise each graph
has two edges between \(B\) and \(C\). If the two edges of \(G\) meet distinct vertices of \(C\), we are done. Otherwise the two remaining edges meet distinct vertices of \(B\). Again one cut meets three vertices on its side of size
four, contrary to the bound at order seven.

\paragraph{Neighborhoods of the maximum and minimum entries for \(n\ge10\).}
Recall that \(m=n-2\), \(s=s_n\) and \(r=1-s\).
Choose gap potentials \(x,y\) of mean zero and unit norm
on \(G,\overline G\), respectively. Interchange the graphs so that
\(Q=R^2(x)\ge R^2(y)\), where \(R\) denotes the range.
Let \(T=2r/(sQ)\). Lemma~\ref{lem:3} gives
\[
 T(1+\ell^2)\le n-4+n\ell-(2-4/n)\ell^2,\qquad \ell=\sum_i|x_i y_i|.
\]
Replacing \(T\) by \(5n/4-4\) makes the left side exceed the right
by \(n(\ell-1/2)^2+(n/4-2-4/n)\ell^2>0\). Hence \(T<5n/4-4\)
and \(Q>3/4\). Since \(Q=2(r/s)/T\), it suffices to check \(2r/s\ge3(5n/4-4)/4\); the bounds below give this in all three ranges. Here \(r/s=13/4,79/21\) for \(m=8,9\),
respectively, and \(r/s\ge m/2-5/7\) for \(m\ge10\).

Let \(p,q\) attain the maximum and minimum of \(x\), respectively.
Let \(A=N_G(p)\) and \(B=N_G(q)\), choosing the sign so that
\(a=|A|\le b=|B|\). Let \(g=\gamma(G)\).
If \(p,q\) were adjacent, subtracting their vertex equations after
division by the respective degrees would give
\(g\ge1/a+1/b\ge2/m>s\), by retaining just the edge \(pq\) in the
nonnegative drops from the extremes
(see also~\cite[Section~6]{majority}). Thus \(p,q\) are nonadjacent.
The vertex equations give a difference of \((1-g)\sqrt Q\)
between the means on \(A,B\), so \(A\ne B\).
Neither neighborhood contains \(p\) or \(q\), so the two vectors are orthogonal even if \(A\) and \(B\) overlap.
Projecting onto the orthogonal vectors \(\mathbf e_p-\mathbf e_q\)
and \(\mathbf1_A/a-\mathbf1_B/b\) gives
\[
 1\ge Q\left(\frac12+
       \frac{r^2}{1/a+1/b-2|A\cap B|/(ab)}\right).
\]
If \(A,B\) intersect, the denominator is at most \(1/2\) since
\(a,b\ge2\), contradicting \(Q(1/2+2r^2)>1\).
Thus \(A,B\) are disjoint and
\(T\ge(r/s)(1+2r^2/(1/a+1/b))\).
For \(m=8,9\) we obtain \(1/a+1/b>7/10,3/4\), respectively.
For \(m\ge10\), if \(1/a+1/b\le5/6\), then \(r\ge30/37\) gives
\[
 T\ge(r/s)(1+12r^2/5)>(m/2-5/7)\,77/30\ge5n/4-4 .
\]
Thus \(a=2\), since \(a\ge3\) would give \(1/a+1/b\le2/3\). Substituting this into the three strict bounds gives \(b\le4,3,2\), respectively; hence either \(b=2\) or
\((m,b)\in\{(8,3),(8,4),(9,3)\}\).

\paragraph{Edges between the neighborhoods.}
Let \(W=V(G)\setminus\{p,q\}\), \(H=\overline G[W]\),
\(C=W\setminus(A\cup B)\) and \(c=|C|=m-2-b\).
For \(b\ge3\) we claim that \(H\) has at least \(b\) edges between
\(A\) and \(B\). Otherwise at least \(b+1\) of the 2b pairs are edges of \(G\); fix exactly \(e=b+1\) of these edges and compute degrees in this subgraph.
Let \(\Delta\) be the sum of the squared deviations of the selected
degrees from \(e/2\) on \(A\) and \(e/b\) on \(B\).
If the two degrees on \(A\) are \(i\ge e-i\), at most \(e-i\)
vertices in \(B\) have selected degree two. Thus
\[
 \Delta\le i^2+(e-i)^2+e+2(e-i)-e^2(1/2+1/b).
\]
The right-hand side is convex in \(i\), so its maximum occurs at \(\lceil e/2\rceil\) or \(b\). Both endpoints give \(8/3\) for \(b=3\); for \(b=4\) they give \(13/4\) and \(21/4\). Thus \(\Delta\le8/3,21/4\) for \(b=3,4\), respectively.

Let \(f=x/\sqrt Q\) and subtract the respective means on \(A,B\)
from \(f\) to obtain a vector \(z'\) on \(A\cup B\).
The means differ by \(1-g\), so the drops from \(p,q\) to their
respective means sum to \(g\). Let \(u,v\) denote these drops, so \(u+v=g\); the two stars contribute \(2u^2+bv^2+\|z'\|^2\), and minimizing the first two terms subject to \(u+v=g\) gives \(2bg^2/(2+b)+\|z'\|^2\).
Let \(E'\) be the energy on the selected edges. Summing the
differences from \(A\) to \(B\) along these edges gives
\(e(1-g)\le\sqrt{eE'}+\sqrt{\Delta}\,\|z'\|\), since \(z'\)
sums to zero on each side. By Cauchy's inequality and \(g\le4/17\),
\[
 \mathcal E_G(f)\ge g^2+\frac{e^2}{e+\Delta}(1-g)^2
 \ge g^2+\frac{12}5(1-g)^2\ge\frac{124}{85}.
\]
The function \(g^2+\frac{12}5(1-g)^2\) decreases on \([0,4/17]\), where its minimum is \(124/85\).
On the other hand, applying the homogeneous variance estimate of Section~\ref{sec:prelim} to \(f\), noting that \(\|f\|^2=1/Q\), gives
\(2\mathcal V_G(f)\le\mathcal E_G(f)+m/Q\).
Since \(m=8\) or \(9\) and \(Q>3/4\), this yields
\(\mathcal E_G(f)\le sm/((2-s)Q)<64/45<1.43\), proving the claim.

\paragraph{Eliminating the vertices of maximum and minimum entries.}
In \(Z_{\overline G}=rD_{\overline G}-A_{\overline G}\)
the block on \(p,q\) has diagonal entries
\(c_p=r(m-1),\ c_q=r(m+1-b)\) and off-diagonal entries \(-1\).
It is positive definite since \(c_p,c_q>1\). Let
\[
 (u,v,w)=\frac{(c_q-1,c_p-1,1)}{c_pc_q-1}.
\]
By the observation before Proposition~\ref{prop:3}, there is a nonzero
mean-zero vector \(z\) on \(W\) on which the Schur complement is
nonpositive. Let \(X=\sum_A z_i\), \(Y=\sum_B z_i\), so that
\(\sum_C z_i=-X-Y\). The neighbor sums at \(p,q\) in \(W\)
are \(-X,-Y\), and elimination subtracts
\(uX^2+vY^2+w(X+Y)^2\).
Each vertex of \(A\cup B\) has one neighbor among \(p,q\) in
\(\overline G\), and each vertex of \(C\) has two.
Using \(z^{\mathsf T}A_Hz\le\|z\|_1^2/2-\|z\|^2\) from
Lemma~\ref{lem:1}, we obtain
The \(H\)-block contributes \(r\mathcal E_H(z)-s z^{\mathsf T}A_Hz\); its adjacency bound supplies \(s\|z\|^2\), which combines with \(r\|z\|^2\) since \(r+s=1\).
\begin{equation}\label{eq:7}
 \Lambda:=\|z\|^2+r\|z_C\|^2+r\mathcal E_H(z)
       -uX^2-vY^2-w(X+Y)^2\le\tfrac s2\|z\|_1^2 .
\end{equation}
We will find positive weights \(\lambda_i\) such that
\[
 \Lambda\ge\sum_{i\in W}\lambda_i z_i^2,\qquad
 \sum_{i\in W}\frac1{\lambda_i}<\frac2s .
\]
These bounds contradict \eqref{eq:7} by Cauchy's inequality,
since \(z\ne0\).

For \(b=2\) we have
\[
 u=v=\frac1{r(m-1)+1}\le\frac{17}{108},\qquad
 cw=\frac{m-4}{r^2(m-1)^2-1}<\frac3{20}.
\]
For the second bound, replacing \(r\) by \(13/17\) gives an upper
bound decreasing for \(m\ge8\).
Since \(X^2\le2\|z_A\|^2\), \(Y^2\le2\|z_B\|^2\) and
\((X+Y)^2\le c\|z_C\|^2\), we can take \(37/54\) on \(A\cup B\)
and \(8/5\) on \(C\). The reciprocal sum
\(216/37+5(m-4)/8\) is less than \(2/s\) at \(m=8\). At \(m=9\) the sum is \(9-11/296\), and its slope in \(m\) is \(5/8\), so it remains below \(m\) thereafter.

\paragraph{A matching or a star.}
For \(b\ge3\) there are at least \(b\) edges of \(H\) between
\(A\) and \(B\). Either two are disjoint or all share a vertex, since these edges form a bipartite graph. In the latter
case they form a star from one vertex of \(A\) to all of \(B\).

For two disjoint edges take weight \(1\) at their ends, \(7/10\)
on the other \(b-2\) vertices of \(B\), and \(4/3\) on \(C\).
Let \(t\) be the sum of the coordinates at the two matched vertices
of \(B\). Cauchy's inequality on the two matched edges gives \(\tfrac r2(X-t)^2\), and the remaining \(b-2\) coordinates contribute at least \(\frac{3(Y-t)^2}{10(b-2)}\). Together they give
\[
 \tfrac r2(X-t)^2+\frac{3(Y-t)^2}{10(b-2)} .
\]
The coefficient of \(t^2\) is \(rb+3/20>0\), and the minimum occurs at \(t=(2X/5+rY)/(rb+3/20)\).
Minimizing over \(t\) and using \((X+Y)^2\le c\|z_C\|^2\) gives
\begin{equation}\label{eq:8}
 \Lambda-\sum_i\lambda_i z_i^2\ge
 \frac{(X-Y)^2}{2/r+10(b-2)/3}
 +\left(\frac{r-1/3}{c}-w\right)(X+Y)^2-uX^2-vY^2 .
\end{equation}

For the star take weight \(5/4\) at the center, \(3/5\) at the
other vertex of \(A\), and \(1\) elsewhere. If \(t\) is the
coordinate at the center, the contribution from the squares on
\(A\) after deducting the weights, together with the star energy
multiplied by \(r\), is at least
\(\tfrac25(X-t)^2-t^2/4+rb(t-Y/b)^2\).
Minimizing over \(t\) gives
\begin{equation}\label{eq:9}
\begin{aligned}
 \Lambda-\sum_i\lambda_i z_i^2
 &\ge \tfrac25X^2+\tfrac{r}{b}Y^2-\frac{(2X/5+rY)^2}{rb+3/20}\\
 &\qquad+\left(\frac rc-w\right)(X+Y)^2-uX^2-vY^2 .
\end{aligned}
\end{equation}
Write each lower bound as \(a_0X^2+2b_0XY+c_0Y^2\).
For \((m,b)=(8,3),(8,4),(9,3)\), substitute \(c=m-2-b\) and
\(r=1-s\). In all three cases \(a_0>0\) and \(a_0c_0-b_0^2>0\)
for both \eqref{eq:8} and \eqref{eq:9}, so both forms are
nonnegative.
The reciprocal sums for the matching and the star are
\(4+10(b-2)/7+3c/4\) and \(m+7/15\), respectively, both strictly
less than \(2/s\). The star leaves margins \(1/30\) and \(2/35\) at \(m=8\) and \(9\), respectively, and the matching has a smaller reciprocal sum in all three cases. This gives the contradiction even if \(X=Y=0\).
\end{proof}

\section{A leaf in one of the two graphs}\label{sec:3}

For a connected graph \(G\) of order \(n\ge4\) with a leaf, an exact criterion for \(\gamma(G)\ge2/(n-1)\) appears in~\cite[Theorem~8]{majority}. Using both \(G\) and \(\overline G\), we prove the strict bound \(M(G)>s_n\) for such pairs.

\begin{proposition}\label{prop:4}
If \(n\ge6\), both \(G\) and \(\overline G\) are connected and one
of them has a leaf, then \(M(G)>s_n\).
\end{proposition}

\begin{proof}
Let \(s=s_n\) be the threshold of Section~\ref{sec:2}, and assume for contradiction
that \(M(G)\le s\). Then \(m=n-2\), \(r=1-s\), \(\alpha=1/r-r\)
and \(Z_X=rD_X-A_X\) are as in that section. We may assume that \(u\) is a
leaf of \(G\) with neighbor \(v\). Let
\[
 W=V(G)\setminus\{u,v\},\quad F=G[W],\quad H=\overline G[W],
 \quad S=N_{\overline G}(v),\quad T=W\setminus S .
\]
Let \(k=|S|\) and \(\ell=|T|\). Both are positive by connectivity.
When \(\ell\ge3\), we show that \(H\) has a component of order at
least \(m-1\), whose edges bound the difference between the means
of the two sign sets in terms of the energy on \(H\).

Each time we change the ordered triple (graph, leaf, neighbor), we redefine \(W,S,T,k\) and \(\ell\).
We may take \(k\ge2\). Indeed, if \(S=\{w\}\), then \(v\) is a leaf
of \(\overline G\) with neighbor \(w\), giving the new value \(d_G(w)\)
of \(k\). If this is one, take \(w\) as the leaf in \(G\), with
neighbor \(v'\). If again \(k=1\), then \(v,v'\) are adjacent, have
degree \(n-2\) and share all \(n-4\) remaining vertices as neighbors.
Eliminate the leaves \(u,w\) in \(Z_G\) and take values \(z,-z\)
at \(v,v'\). For the vector \(f\) of remaining values, each edge
\(ij\) among these vertices contributes at least \(-s(f_i^2+f_j^2)\).
The resulting form is therefore at least
\[
 2[(n-3)r+1-\alpha]z^2+[2-(n-3)s]\|f\|^2 .
\]
After eliminating both leaves, impose \(x_v+x_{v'}=0\); the quadratic form is positive for every nonzero vector on this hyperplane, contradicting the inertia argument above.

\paragraph{Eliminating the leaf and its neighbor.}
For any nonempty set \(U\), let \(\bar y_U\) be the mean on \(U\)
and \(\Delta_U(y)=\sum_{i\in U}(y_i-\bar y_U)^2\).
Eliminating \(u,v\) in \(Z_{\overline G}\) gives pivots \(rm,rk\), so the two subtractions are \(\sigma^2/(rm)\) and \(t^2/(rk)\).
Since \(r\|y_S\|^2-t^2/(rk)=r\Delta_S(y)-\alpha t^2/k\), with \(t=\sum_S y_i\) and \(\sigma=\sum_W y_i\) the remaining form is
\[
 r\mathcal E_H(y)-s y^{\mathsf T}A_Hy+r\|y\|^2
      +r\Delta_S(y)-\alpha t^2/k-\sigma^2/(rm).
\]
Let \(J\) be the sum of \(|y_i y_j|\) over nonedges of \(H\) within
sign sets and edges between the sign sets, assigning zeros arbitrarily.
As in Lemma~\ref{lem:1}, the two sets have absolute masses
\((\|y\|_1\pm\sigma)/2\), so
\(y^{\mathsf T}A_Hy=(\|y\|_1^2+\sigma^2)/2-\|y\|^2-2J\).
For each hyperplane through the origin in the remaining coordinate space, there is a nonzero vector \(y\) in that hyperplane satisfying
\begin{equation}\label{eq:10}
 \|y\|^2+r\Delta_S(y)+r\mathcal E_H(y)+2sJ
 \le \frac{s}{2}\|y\|_1^2+\frac{\alpha}{k}t^2
       +\left(\frac1{rm}+\frac s2\right)\sigma^2 .
\end{equation}
In \(Z_G\) the corresponding pivots are \(r,r\ell-\alpha\).
For \(n\ge7\) and \(\ell\ge2\) both are positive since \(r\ell-\alpha\ge2(31/50)-\alpha>0\); at order six with \(\ell=2\) the second pivot is negative, so we retain the coordinate at \(v\) below. Hence the form
\begin{equation}\label{eq:11}
 \Phi(x)=r\mathcal E_F(x)-s x^{\mathsf T}A_Fx
       +r\|x_T\|^2-\frac{(\sum_T x_i)^2}{r\ell-\alpha}
\end{equation}
cannot be positive definite on any hyperplane. Recall from
\eqref{eq:3} that if \(F\) contains all edges between the two
parts of a partition of \(W\), each of size at least two, then the
first two terms of \eqref{eq:11} together are at least
\(h\|x\|^2+(1+r)(\sum_A x_i)^2\) for mean-zero \(x\), where
\(A\) is either part and \(h=2-sm/2\). For the thresholds in this proof, \(sm<2\), so \(h>1\). For the part \(A\), \eqref{eq:3} gives coefficient \(h+(m-|A|-2)(1-s/2)\) on \(\|x_A\|^2\).

\paragraph{At most two neighbors in \(W\).}
Let \(d=1-\alpha=1+r-1/r\).
We first treat \(\ell\le2\). In \eqref{eq:10} take
\(\sigma=-t/2\). If \(t=0\), then
\(\|y\|^2\le sm\|y\|^2/2\), which is impossible. Normalize to
\(\sum_S y_i=1,\ \sum_T y_i=-3/2\). With \(\Delta_U\) denoting
 the sum of squared deviations from the mean on \(U\), we obtain
\begin{equation}\label{eq:12}
 (1+r)\Delta_S+\Delta_T+\delta+r\mathcal E_H(y)+2sJ
 \le\tfrac s2\|y\|_1^2,\qquad
 \delta=\frac d k+\frac9{4\ell}-\frac14\left(\frac1{rm}+\frac s2\right).
\end{equation}
Use \(\|y\|_1^2\le2(k\|y_S\|^2+\ell\|y_T\|^2)\); the constant after removing the deviations is \(1+9/4\).
By Cauchy's inequality the right side is at most
\(s(13/4+k\Delta_S+\ell\Delta_T)\).
Since \(ks<1+r\) and \(\ell s<1\), this forces \(\delta\le13s/4\).
For \(\ell=1\) we have \(d/k>-1/8\) and
\(1/(rm)+s/2<3/4\), a contradiction. For \(\ell=2,\ m\ge6\),
we have \(d>0\) and \(1/(rm)+s/2<2/5\), so
\(\delta>9/8-1/10>65/64\ge13s/4\).

Thus \(\ell=2\) and \((k,s)=(2,15/32)\) or \((3,19/50)\).
We show that \(S\) is strictly positive and \(T\) strictly negative.
Give each entry a sign \(\epsilon_i\in\{-1,1\}\), assigning zeros on \(S\) to the negative set and those on \(T\) to the positive set, and let \(a_1,b_1\) be the averages of \(\epsilon\) on \(S,T\).
Centering the signs on each part and applying Cauchy's inequality
in \eqref{eq:12} gives
\[
 \frac2s\le K(1-a_1^2)+2(1-b_1^2)+(a_1-3b_1/2)^2/\delta,\qquad K=k/(1+r).
\]
Here \(b_1=0\) or \(-1\). For \(b_1=0\) the right side is at most
\(2+\max\{K,1/\delta\}<2/s\). If \(b_1=-1\) and \(a_1\ne1\), it is at
most \(K+(\tfrac52-2/k)^2/\delta<2/s\) in both cases.
This proves the sign assertion.

There must be an edge of \(H=\overline G[W]\) between \(S,T\).
Otherwise \(F=G[W]\) contains all such edges. Eliminate only \(u\)
in \(Z_G\), retaining the coordinate at \(v\) since \(2r-\alpha\)
is negative at order six. Let \(Y=\sum_T x_i\) and restrict to
\(x_v=-3Y\). Bounding the contribution of each internal edge \(ij\)
below by \(-s(x_i^2+x_j^2)\) gives the lower bound
\[
 A\|x_S\|^2+B\|x_T\|^2-2Y\sum_S x_i+[6+9(2r-\alpha)]Y^2,
 \quad A=2r-s(k-1),\quad B=(k+1)r-s .
\]
Both \(A\) and \(B\) are positive. Completing squares on the two parts
leaves the coefficient \(B/2-k/A+6+9(2r-\alpha)\) of \(Y^2\), which
is positive in both cases. This gives positive definiteness on the
hyperplane, a contradiction.

Let \(a=1/k\) and \(b=3/4\), and denote the least absolute values on
\(S,T\) by \(a-x,b-z\), respectively. Then \(x,z\ge0\),
\((1+r)\Delta_S\ge L_0x^2\) with \(L_0=(1+r)k/(k-1)\), and
\(\Delta_T=2z^2\). The edge just found contributes at least
\(r((a-x)^2+(b-z)^2)+2(a-x)(b-z)\) to \(r\mathcal E_H+2sJ\).
The two vertices of \(T\) contribute \(4rz^2\) if adjacent and
\(2s(b^2-z^2)\) otherwise. Dropping \(2xz\) and completing squares
in \(x,z\) bounds the left side of \eqref{eq:12} below by
\[
 \delta+r(a^2+b^2)+2ab-\frac{(ra+b)^2}{L_0+r}
 -\max\left\{\frac{(rb+a)^2}{2+5r},\
              \frac{(rb+a)^2}{2+r-2s}-2sb^2\right\}.
\]
In both cases this exceeds \(2589710911/1735938000>149/100\), whereas the right side is \(25s/8\le375/256\), so the contradiction is strict.

\paragraph{A component of order at least \(m-1\) for \(\ell\ge3\).}
We are left with \(\ell\ge3\), hence \(m\ge5\) and
\(d=1-\alpha>0\). We claim that \(H=\overline G[W]\) has a
component of order at least \(m-1\). Otherwise its components
can be grouped into two sets \(A,B\) of size at least two; if \(m=5\), choose \(A\) of size two, and if all components are isolated, take any two vertices. Then \(F=G[W]\)
contains every edge between the sets. On the mean-zero hyperplane
let \(X=\sum_S x_i=-\sum_T x_i\). Equations~\eqref{eq:11}
and~\eqref{eq:3} give, with \(h=2-sm/2>1\),
\[
 \begin{aligned}
 \Phi(x)+X^2/(r\ell-\alpha)
 &\ge h\|x_S\|^2+(h+r)\|x_T\|^2\\
 &\ge\left(\frac1k+\frac{1+r}{\ell}\right)X^2 .
 \end{aligned}
\]
For \(m\ge6\) we have \((\ell/k+1+r)(r-\alpha/\ell)>1\).
For \(m=6,7\) use \(k\le4,\ r\ge11/16,\ \alpha<4/5\),
and for \(m\ge8\) use \(r\ge13/17,\ \alpha<11/20\).
Thus \(\Phi\) is positive definite on this hyperplane, a contradiction.

For \(m=5\), \(k=2,\ \ell=3\). The two-vertex part \(A\) of the
component partition contributes an extra \((1-s/2)\|x_A\|^2\)
to the first line by \eqref{eq:3}.
Let \(\tilde z\) take the means \(X/2,-X/3\) on \(S,T\). With \(c=1-s/2>4/5\),
\[
 \|x-\tilde z\|^2+c\|x_A\|^2\ge\frac{c}{1+c}\|\tilde z_A\|^2\ge\tfrac49\|\tilde z_A\|^2\ge8X^2/81 .
\]
Thus the coefficient of \(X^2\) is at least
\(h/2+(h+r)/3+8/81=19123/16200>1.18\), while \(1/(3r-\alpha)=775/672<1.18\).
If \(X=0\), the positive definite terms in the first line suffice. This proves the claim.

Apply~\eqref{eq:10} on the hyperplane \(\sigma=0\) and choose a new nonzero \(y\) there.
Since the total sum is zero, we normalize the two sign sets to have absolute mass one each
and choose the sign so that \(t=\sum_S y_i\ge0\). Let \(P,Q\) be the positive and negative sets, respectively, assigning
zeros on \(S\) to \(Q\) and those on \(T\) to \(P\). Let
\(p=|P|\) and \(q=|Q|\). Then
\begin{equation}\label{eq:13}
 2s\ge\|y\|^2+r\Delta_S-\alpha t^2/k+r\mathcal E_H(y).
\end{equation}
In particular \(t>0\), since \(2s<4/m\le\|y\|^2\).
Also \(t^2/k\le\|y_P\|^2\), so
\[
 2s\ge d\|y_P\|^2+\|y_Q\|^2+r\mathcal E_H(y)\ge d/p+1/q .
\]
Since \(2s<1\), we have \(q\ge2\).

\paragraph{The sign on \(S\).}
Suppose that some entry on \(S\) is nonpositive. The other
\(k-1\) entries then sum to at least \(t\), and \(0<t\le1\).
Consequently
\[
 r\Delta_S-\alpha t^2/k
 \ge\left(\frac{r}{k-1}-\frac1{rk}\right)t^2
 =\left(\frac{(sk-1)^2}{rk(k-1)}-\frac{s^2}r\right)t^2
 \ge-\frac{s^2}r .
\]
By \eqref{eq:13}, \(\|y\|^2+r\mathcal E_H(y)\le2s+s^2/r=\alpha<1\),
so both sets have at least two vertices. The component of order at least \(m-1\)
therefore contains an edge between the sign sets. Let \(L=1/p+1/q\), the difference between the means of the two sets. It is the sum of the
difference of \(y\) along this edge and the deviations at its two ends. A deviation
from the mean on a set of size \(i\) has square at most \(1-1/i\)
times the sum of squared deviations. Hence Cauchy's inequality gives
\[
 \alpha\ge L+\frac{L^2}{1/r+2-L}
 \ge\frac4m+\frac{16/m^2}{1/r+2-4/m}.
\]
For \(5\le m\le10\), \(ms\le1.9\) and \(r\ge0.62\). Hence
\[
 m^2(\alpha-4/m)=\frac{(ms)^2}r-2m(2-ms)
 \le\frac{1.9^2}{0.62}-1<4.9<\frac{16}{1/r+2-4/m}.
\]
Here \(2m(2-ms)\ge1\) and \(1/r+2-4/m\le50/31+8/5\), so substituting these bounds gives the strict contradiction.
For \(m\ge11\) we have
\(m^2(\alpha-4/m)=(5/3-49/(36m^2))/r<4<16/(1/r+2)\).
Thus every entry on \(S\) is positive. We will compare the means on
\(S,Q\) when \(m\le10\) and on \(P,Q\) when \(m\ge11\).

\paragraph{Paths to the negative set for \(5\le m\le10\).}
Recall that \(Q\subseteq T\) is the negative set of size \(q\ge2\) and mass one, and let \(j=\ell-q\). The component of \(H=\overline G[W]\) of order at least \(m-1\)
meets both \(S\) and \(Q\), so a path joins them.

In fact \(H\) has at least two edges between \(S\) and \(T\). Otherwise \(F=G[W]\)
contains all such edges with at most one exception \(ii'\).
The complete-cut case follows directly from \eqref{eq:3}. If exactly one edge \(ii'\) is missing, add it, apply \eqref{eq:3}, and subtract its contribution \(r(x_i^2+x_{i'}^2)-2x_ix_{i'}\) once.
In the lower bound on \(\Phi\) from \eqref{eq:11},
the coefficient of \((\sum_S x_i)^2\) is
\(1+r-1/(r\ell-\alpha)>0\), since \(r>3/5,\ \alpha<1\).
After subtracting the diagonal terms, the coefficients of
\(\|x_S\|^2,\|x_T\|^2\) are at least
\[
 h+(\ell-2)(1-s/2)-r>1,\qquad h+(k-2)(1-s/2)>1,
 \qquad h=2-sm/2 .
\]
These bounds absorb \(2|x_i x_{i'}|\), a contradiction.

\paragraph{Comparing the two means.}
We claim that
\[
 (1+r)\Delta_S+\Delta_Q+r\mathcal E_H(y)\ge\frac{(t/k+1/q)^2}{\mathcal D},
 \qquad \mathcal D=\frac{j+1/2}r+\frac{1/2-1/k}{1+r}+1-\frac1q .
\]
The squared difference between the mean on a set of size \(N\)
and the mean on \(\tau\) of its vertices is at most \(1/\tau-1/N\)
times the sum of squared deviations on the set, by centering the indicator of the subset. Apply Cauchy's
inequality to the deviations at the two ends of a shortest \(S\)--\(Q\) path and to the successive differences along that path.
Averaging the two differences gives squared coefficient norm \(1/2\) on the edges; the distinct endpoints on at least one side give the stated saving.
If \(j=0\), we average two edges between \(S\) and \(T\).
They contribute \(1/(2r)\) to the denominator. Their ends
differ on at least one side, reducing the contribution from the
deviations at the ends of the two edges by at least \(1/(2(1+r))\).
If \(j\ge1\), a shortest path has length at most \(j+1\), since
only \(j\) vertices lie outside \(S\cup Q\). A path of length at
most \(j\) gives denominator \(j/r+(1-1/k)/(1+r)+1-1/q<\mathcal D\).
If the length is \(j+1\), all \(j\) vertices occur on the path.
Every edge from \(S\) to \(T\) must end at the first internal vertex, or the path could be shortened. Thus two distinct \(S\)--\(T\) edges meet this vertex and have distinct ends in \(S\). Averaging them saves \(1/(2r)\) on the edges and \(1/[2(1+r)]\) on \(S\); using the remaining \(j\) edges then proves the claim.

Split \(\|y\|^2\) in \eqref{eq:13} over \(S,Q,T\setminus Q\),
with respective masses \(t,1,1-t\). The bound just obtained gives
\begin{equation}\label{eq:14}
 2s\ge\frac1q+\frac{dt^2}{k}+\frac{(1-t)^2}{j}
              +\frac{(t/k+1/q)^2}{\mathcal D},
\end{equation}
where the third term is omitted for \(j=0\), in which case \(t=1\).
For fixed \(j\), we bound the right-hand side of \eqref{eq:14} independently of \(k\) and \(q\) by combining a linear lower bound with Cauchy's inequality.
We eliminate \(p\) and \(q\) by applying
\(\xi^2/\mathcal D\ge2a\xi-a^2\mathcal D\) followed by Cauchy's inequality.

For \(j=0\), take \(a=6s/5\). Since \(s\le0.38\) and \(r\ge0.62\),
\[
 d+2a+\frac{a^2}{1+r}
 =1+s\left(\frac25-\frac{s}{r}+\frac{36s}{25(1+r)}\right)
 >1+s(0.4-0.9s)>1 .
\]
Since \(31/50\le r<1\), we have \(1/r-36/[25(1+r)]\le50/31-18/25<0.9\).
Thus \(k+q=m\) and \eqref{eq:14} give
\[
 \frac{(2+a)^2}{m}\le\frac1k+\frac{(1+a)^2}q
 <2s+a^2\left(1+\frac1{2r}+\frac1{2(1+r)}\right)<2s+\frac{17a^2}8 .
\]
As \(ms\le1.9\), this implies \((2+6s/5)^2<1.9(2+3.06s)\),
contrary to \(0.2-1.014s+1.44s^2>0\). Yet this quadratic is positive for all real \(s\), since its leading coefficient is positive and \(1.014^2-4(0.2)(1.44)<0\).

For \(j\ge1\), let \(\kappa=k+dj\). The two middle terms of
\eqref{eq:14} sum to
\(d/\kappa+(k\kappa/j)(t/k-1/\kappa)^2\).
Let \(u=t/k-1/\kappa\) and \(v=1/\kappa+1/q\), so \(u^2/B+(u+v)^2/\mathcal D\ge v^2/(B+\mathcal D)\) with \(B=j/(k\kappa)\).
Combining the square with the last term gives
\begin{equation}\label{eq:15}
 2s\ge\frac1q+\frac d\kappa+\frac{(1/\kappa+1/q)^2}{\mathcal D+j/(k\kappa)} .
\end{equation}
At \(m=5\), since \(j\ge1\) and \(k+q+j=5\), we have \(k=q=2\) and \(j=1\); the right-hand side of \eqref{eq:15} is \(499932/611141>4/5>2s\). For \(6\le m\le10\) use \(j/(k\kappa)=(1/k-1/\kappa)/d\)
and \(k\ge2\) to obtain
\[
 \mathcal D+\frac j{k\kappa}\le\frac{j+1/2}{r}+1+\frac1{2d}-\frac1q-\frac1{d\kappa}.
\]
Taking \(a=2s/3\) in the linear bound for the last term of
\eqref{eq:15} and using \(\kappa+q=m-\alpha j\), we get
\[
 \begin{aligned}
 2s+a^2\left(\frac{j+1/2}r+1+\frac1{2d}\right)
 &\ge \frac{(1+a)^2}{q}+\frac{(d+a)^2}{d\kappa}\\
 &\ge \frac{\big(1+a+(d+a)/\sqrt d\big)^2}{m-\alpha j}.
 \end{aligned}
\]
After multiplication by \(m-\alpha j\) the left side is a concave
quadratic in \(j\). Its value at two is less than at one, since
\(r\alpha=s(2-s)\) and
\[
 m-2\alpha<\frac{46}{5}<
 (2-s)\left(\frac92+\frac72s\right)
 <(2-s)\left[\frac92+s\left(\frac3{2r}+1+\frac1{2d}\right)\right].
\]
Here \(7/37\le s\le5/16\), \(r\le30/37\) and \(d<3/5\).
Concavity alone shows the differences decrease; with \(C=3/(2r)+1+1/(2d)\), \(r[F(2)-F(1)]/a^2=m-2\alpha-(2-s)(9/2+sC)<0\) shows the first step is downward, so \(F(j)\le F(1)\) for every positive integer \(j\). Thus the maximum over positive integers occurs at one.
For \(s=s_{m+2}\), \(6\le m\le10\), we have
\[
 \left(1+a+\frac{d+a}{\sqrt d}\right)^2
 -(m-\alpha)\left[2s+a^2\left(\frac3{2r}+1+\frac1{2d}\right)\right]
 >\frac1{125},
\]
a contradiction. The last inequality follows by substituting
\(5/16,267/1000,4/17,21/100,7/37\), respectively, for \(s\).
Writing the left side as \(U+V/\sqrt d\) with \(V=2(1+a)(d+a)\), all five cases have \(U<0\), \(V>0\) and \(V^2-d(1/125-U)^2>1/500\), so squaring preserves direction and only rational arithmetic is needed.

\paragraph{Consecutive differences for \(m\ge11\).}
Let \(U_0\) be the component of \(H=\overline G[W]\) of order at
least \(m-1\). For \(m\ge11\) we have \(s=2/m-7/(6m^2)\).
In this range
\[
 r\ge33/40,\qquad \nu:=m\alpha=4+\frac{5/3-49/(36m^2)}{mr}<21/5,
 \quad d\ge34/55,\quad ms/r=\nu-ms<7/3 .
\]
The sign sets \(P,Q\) have sizes \(p,q\) and absolute masses
one. Recall from \eqref{eq:13} that
\(2s\ge d\|y_P\|^2+\|y_Q\|^2+r\mathcal E_H(y)\ge d/p+1/q\).
We already know \(p\ge k\ge2\) and \(q\ge2\). If \(q=2\), then \(1/q>2s\); if \(p=2\), then \(d/p+1/q>2s\).
Thus \(p,q\ge3\), since \(1/2>2s\) and
\(d/2+1/(m-2)>1/2-9/(8m)>2s\).

We sort the entries on \(U_0\), keeping the sign sets consecutive.
The energy dominates the sum of squared consecutive differences.
Each nonempty proper prefix of the ordering of \(U_0\) has an edge to its complement in \(U_0\), so each consecutive difference is counted at least once; the square of each edge difference dominates the sum of the squared differences it crosses.
Keep the difference between the sign sets and the first difference on
either side of it. Each sign set has at least two vertices in \(U_0\).
For \(U=P,Q\), take \((j,c)=(p,d),(q,1)\), respectively.
Let \(i,i'\) be the two vertices of \(U\cap U_0\) nearest the change
of sign, in that order. We take the mean and \(\Delta_U\) over all
of \(U\). The squared deviation of \(y_i\) from this mean is at most
\[
 C_j(c)\big[c\Delta_U(y)+r(y_i-y_{i'})^2\big],
 \qquad C_j(c)=\frac{1/2-1/j}{c}+\frac1{2(c+2r)} .
\]
On all of \(U\), decompose \(e_i-1_U/j\) as \((e_i+e_{i'})/2-1_U/j\) plus \((e_i-e_{i'})/2\); these vectors are orthogonal.
Indeed, split the deviation at the mean of \(y_i,y_{i'}\).
The two resulting linear forms have orthogonal coefficient vectors
of squared norms \(1/2-1/j\) and \(1/2\). Apply Cauchy's inequality
with weights \(c,c+2r\). Now apply Cauchy's inequality to the deviations of the last vertex of one sign set and the first of the other, and to the difference of their values. With \(L=1/p+1/q\), the difference
between the means of the two sets, this gives
\begin{equation}\label{eq:16}
 2s\ge d/p+1/q+L^2/B,\qquad B=1/r+C_p(d)+C_q(1).
\end{equation}

Since \(1/(pd)+1/q\ge(1+\sqrt d)^2/(md)\) and
\(1+2\sqrt d-2d/3>21/10>\nu/2\), we have
\[
 B<2+\frac{ms/r-5/3}{m}+\frac1{2(d+2r)}+\frac1{2(1+2r)}
 <\frac{247}{100}.
\]
For \(m\ge11\), \(ms/r<7/3\), \(r\ge33/40\) and \(d\ge34/55\), this gives \(B<2155456/872751<247/100\).
As in the path estimate, use \(L^2/B\ge2aL-a^2B\), now with
\(a=8/(5m)\). By \eqref{eq:16} and Cauchy's inequality,
\[
 \begin{aligned}
 2sm^2
 &>m^2\left(\frac{d+2a}{p}+\frac{1+2a}{q}\right)
             -\frac{64}{25}\cdot\frac{247}{100}\\
 &>2m+\frac{11}5+2\sqrt{(m-1)(m+16/5)}
             -\frac{64}{25}\cdot\frac{247}{100}\\
 &>4m-\frac73=2sm^2 .
 \end{aligned}
\]
Since \(m(d+2a)=m-\nu+16/5>m-1\) and \(m(1+2a)=m+16/5\), both the linear and the square-root terms have the asserted bounds.
The last step uses \((m-1)(m+16/5)>(m+9/10)^2\) for \(m\ge11\). After this substitution the lower bound exceeds \(4m-7/3\) by \(4+7/3-(64/25)(247/100)=19/1875\).
\end{proof}

\section{The first two values and the small orders}\label{sec:4}

\begin{proof}[Proof of Theorems~\ref{thm:1}--\ref{thm:3}]
For \(n\ge6\), Proposition~\ref{prop:2} gives the first
two values \(\beta_n=\gamma(B_n)\), \(\eta_n=\gamma(B_n^-)\)
and their unique attaining pairs when one graph is disconnected.
If both are connected, Propositions~\ref{prop:3} and~\ref{prop:4}
give \(S(G)\ge M(G)>s_n\ge\eta_n\), where \(s_n\) is the upper
bound for \(\eta_n\) established at the start of Section~\ref{sec:2}.
At order five Proposition~\ref{prop:2} still applies,
so we need only compare the connected pairs.

Suppose that \(G,\overline G\) are connected and choose \(G\) with at most five edges. If \(G\) is a tree, it is \(P_5\) or the subdivided \(K_{1,3}\), since \(\overline{K_{1,4}}\) is disconnected. Otherwise \(G\) is unicyclic. A cycle of length five or four gives \(C_5\) or \(C_4\) with a leaf. For a triangle, attaching a path of length two to it gives the complement of the graph obtained by adding a pendant vertex to \(C_4\). Attaching two leaves at the same vertex gives a universal vertex, and attaching them at distinct vertices gives the bull.

Table~\ref{tab:1} gives the transition polynomial for one member \(H\) of each pair, up to a constant factor after removal of \(t-1\). The gap is one minus the largest remaining root. Since \(\det(tD_H-A_H)=\det(D_H)\det(tI-D_H^{-1}A_H)\), the largest remaining root gives \(1-\gamma(H)\).
\begin{localtable}
\caption{One graph from each complementary pair of connected graphs of order five.}\label{tab:1}
\[
\begin{array}{lcc}
\toprule
 H & \det(tD_H-A_H)/(t-1) & \gamma(H)\\
\midrule
 \overline{P_5} & 2t(3t-1)(2t+1)(6t+5) & 2/3\\
 \overline{G}\text{ for the subdivided }K_{1,3}
 & 2(3t+1)^2(3t^2+t-1) & (7-\sqrt{13})/6\\
 C_5 & 2(4t^2+2t-1)^2 & (5-\sqrt5)/4\\
 C_4\text{ with a leaf} & 4t(t+1)(6t^2-1) & 1-1/\sqrt6\\
 \text{bull} & 2t(3t+2)(3t^2+t-1) & (7-\sqrt{13})/6\\
\bottomrule
\end{array}
\]
\end{localtable}
\noindent Only the bull and the complement of the subdivided \(K_{1,3}\) attain the smallest entry in the gap column. The bull is self-complementary. The subdivided \(K_{1,3}\) has gap \(1-1/\sqrt3\), since its transition polynomial is \(t(t^2-1)(t^2-1/3)\). Thus the smallest maximum among connected pairs is \((7-\sqrt{13})/6\), with the two attaining pairs stated. This lies strictly between \(\beta_5\) and \(\eta_5\).

To compare sums, each member of a connected pair at order five has maximum degree at most three. On a mean-zero unit vector, the degree-weighted variance is therefore at most three. As in Section~\ref{sec:3}, sorting the entries bounds the energy below by \(\mu_2(P_5)=2-2\cos(\pi/5)\). Using Table~\ref{tab:1} for one graph and this bound for the other gives
\[
 S(G)\ge(7-\sqrt{13})/6+(3-\sqrt5)/6>(5-\sqrt5)/4=\eta_5.
\]
The final difference is \((5+\sqrt5-2\sqrt{13})/12>0\), since \((5+\sqrt5)^2>52\).

At order four two connected members must both be trees. Only the self-complementary path \(P_4\) qualifies; as \(P_4\) is self-complementary, \(M(P_4)=1/2\) and \(S(P_4)=1\). The other pairs are represented by \(B_4\), \(K_{1,3}\), \(C_4\), \(K_4-e\) and \(K_4\), with respective gaps \(\beta_4=(15-\sqrt{33})/12,1,1,1,4/3\) and disconnected complements. Thus the second value of \(M\) is \(\beta_4\), attained only by \(B_4\), and the second value of \(S\) is one, attained by \(P_4,K_{1,3},C_4,K_4-e\), up to complementation. At order three \(P_3\) and \(K_3\) give the two values \(1,3/2\) of each objective. At order two there is no second value.
\end{proof}

\section{Conclusion}
In Table~\ref{tab:2} we use \(\beta_n=\gamma(B_n)\) for \(n\ge3\) and \(\eta_n=\gamma(B_n^-)\) for \(n\ge5\). A dash indicates that no second distinct value exists.
\begin{localtable}
\caption{The two smallest distinct values of the sum and the larger gap.}\label{tab:2}
\[
\begin{array}{c@{\qquad}cc@{\qquad}cc}
\toprule
 &\multicolumn{2}{c}{S}&\multicolumn{2}{c}{M}\\
\cmidrule(lr){2-3}\cmidrule(lr){4-5}
 n&\text{first}&\text{second}&\text{first}&\text{second}\\
\midrule
 2&2&\text{--}&2&\text{--}\\
 3&1&3/2&1&3/2\\
 4&\beta_4&1&1/2&\beta_4\\
 5&1/2&(5-\sqrt5)/4&1/2&(7-\sqrt{13})/6\\
 n\ge6&\beta_n&\eta_n&\beta_n&\eta_n\\
\bottomrule
\end{array}
\]
\end{localtable}
\noindent For \(n\ge6\), deleting one edge in a largest clique of the base of \(B_n\) gives the unique runner-up for both \(S\) and \(M\), up to isomorphism and complementation; the representatives are \(B_n\) and \(B_n^-\). At order five the minima still agree. Exactly two pairs attain the second smallest value of \(M\), and in each pair both graphs are connected. At order four the two minima are attained by different pairs.

\section*{Declaration of AI use in research and manuscript preparation}

During the preparation of this work, the authors used OpenAI Codex to assist in developing parts of the mathematical arguments, conducting exploratory calculations, searching the literature, and checking the proofs. OpenAI Codex (GPT-6.3 Astra) was also used to assist with the drafting and revision of the manuscript, and Hy4 Flash was used for English language polishing. The proofs presented in this paper do not rely on computational output. The authors have reviewed and verified the mathematical arguments and take full responsibility for the content of the manuscript.

\section*{Funding}
The research of all authors was supported by the Fundamental and Interdisciplinary Disciplines Breakthrough Plan of the Ministry of Education of China (JYB2025XDXM207). The second author was also supported by the National Science Foundation for Young Students of China (PhD candidate) (No.~125B2018).

\end{document}